\documentclass[12pt,reqno]{amsart}

\usepackage{amsmath,amssymb}
\usepackage{hyperref}
\hypersetup{colorlinks=true,linkcolor=black,citecolor=black,urlcolor=blue}
\usepackage[margin=1in]{geometry}

\theoremstyle{plain}
\newtheorem{theorem}{Theorem}[section]
\newtheorem{corollary}[theorem]{Corollary}
\newtheorem{lemma}[theorem]{Lemma}
\newtheorem{proposition}[theorem]{Proposition}
\theoremstyle{remark}
\newtheorem*{remark}{Remark}

\newcommand{\logb}[1]{\log\!\left(#1\right)}
\newcommand{\imod}[1]{\,\left(\textnormal{mod }#1\right)\,}

\begin{document}

\title[Primes in arithmetic progressions in short intervals]{Explicit estimates for primes in arithmetic progressions in short intervals under GRH}

\author[A.~Dudek]{Adrian~Dudek}
\address{School of Mathematics and Physics, The University of Queensland, St Lucia, QLD 4072, Australia}
\email{a.dudek@uq.edu.au}

\author[E.~S.~Lee]{Ethan~Simpson~Lee}
\address{University of the West of England, School of Computing and Creative Technologies, Coldharbour Lane, Bristol, BS16 1QY}
\email{ethan.lee@uwe.ac.uk}
\urladdr{\url{https://sites.google.com/view/ethansleemath/home}}

\begin{abstract}
Assuming the Generalised Riemann Hypothesis, we obtain explicit two-sided estimates for primes in arithmetic progressions in short intervals. Our approach combines trapezoidal smoothing with explicit formulae and estimates for sums over zeros of Dirichlet $L$-functions. We also derive corresponding bounds for the unweighted prime-counting function and apply these estimates to obtain an explicit condition guaranteeing primes in specified residue classes between consecutive cubes.
\end{abstract}

\maketitle
\enlargethispage{2.5pt}

\section{Introduction}

Let $\varphi(q)$ denote Euler's totient function, suppose that $(a,q)=1$, and assume the Generalised Riemann Hypothesis (GRH) for Dirichlet $L$-functions modulo $q$. Let $\Lambda(n)$ denote the von Mangoldt function, and write
\begin{align*}
    \pi(x,q,a) &= \sum_{\substack{p\leq x\\p\equiv a\pmod q}} 1,\\
    \theta(x,q,a) &= \sum_{\substack{p\leq x\\p\equiv a\pmod q}} \log p, \quad\text{and} \\
    \psi(x,q,a) &= \sum_{\substack{n\leq x\\n\equiv a\pmod q}} \Lambda(n).
\end{align*}
Greni\'{e}, Molteni, and Perelli~\cite{GrenieMolteniPerelli} proved that there exist absolute
constants $x_0,c_1,c_2>0$ such that, if $x\geq x_0$ and
$c_1\varphi(q)\sqrt{x}\log x\leq h\leq x$, then
\begin{equation*}
    \pi(x+h,q,a)-\pi(x,q,a)\geq
    \frac{c_2h}{\varphi(q)\log x}.
\end{equation*}
Their constants are not explicit. Dudek, Greni\'{e}, and Molteni
\cite{DudekGrenieMolteni} subsequently obtained explicit GRH results
for primes in arithmetic progressions in symmetric intervals: their
theorems give either one prime or at least $\sqrt{x}$ primes within a
specified distance of $x$, with tabulated parameters and explicit
restrictions on $x$.

Our emphasis is different. We give explicit two-sided estimates for the short-interval increments of $\psi$ and $\theta$, with computable errors depending on $x$, $q$, and $h$. These lead to corresponding bounds for $\pi(x+h,q,a)-\pi(x,q,a)$. The lower bound on $h$ in Theorem~\ref{thm:main} is a condition for the estimate, not by itself a guarantee that $(x,x+h]$ contains a prime. For explicit global bounds, see~\cite{LeePNTPAP} for arithmetic progressions under GRH and~\cite{LeeNosalPNT} for the classical counting functions under RH.

\begin{theorem}\label{thm:main}
Assume the GRH, and suppose $x\geq e^{10}$, $q\geq3$, and $(a,q)=1$. We let
\begin{equation*}
    \mathfrak{S}_q(x)
    = \frac{3}{16}+\frac{1.98\pi}{\log x}
      +\left(\frac{3}{\sqrt{2}\pi}+1.652\right)
       \frac{\varphi(q)}{x^{1/4}}
\end{equation*}
and
\begin{equation*}
    \mathcal E_q(x,h)=\frac1\pi\left(
        \log\frac{\pi h}{\varphi(q)\sqrt{x}\log x}
        +\log(1.08e^{3.5})
        +\frac{\mathfrak S_q(x)\log x}{x^{1/4}}\right).
\end{equation*}
If
\begin{equation*}
    \frac{2\varphi(q)\sqrt{x}\log x}{\pi}\leq h\leq x^{3/4},
\end{equation*}
then
\begin{equation}\label{eqn:SI_result_psi_explicit}
    \frac{\bigl|\psi(x+h,q,a)-\psi(x,q,a)-h/\varphi(q)\bigr|}
         {\sqrt{x}\log(xq^2)}
    \leq \mathcal E_q(x,h)
       +\frac{0.52}{\sqrt{x}}.
\end{equation}
Under the same assumptions, we also have
\begin{equation}\label{eqn:SI_result_theta_explicit}
    \frac{\bigl|\theta(x+h,q,a)-\theta(x,q,a)-h/\varphi(q)\bigr|}
         {\sqrt{x}\log(xq^2)}
    \leq \mathcal E_q(x,h)
       +\frac{0.52}{\sqrt{x}}
       +\frac{0.0451\log x}{\log(xq^2)}.
\end{equation}
\end{theorem}

\begin{remark}
A Lean formalisation of an announced proof of the GRH for Dirichlet $L$-functions has been released~\cite{AlpogeGRH2026} and independently checked~\cite{SutherlandGRH2026}. We continue to treat the GRH as an assumption here, pending further scrutiny by the mathematical community. Should this (or any competing) proof ultimately be accepted, Theorem~\ref{thm:main} and its consequences would hold unconditionally.
\end{remark}

In Section~\ref{sec:notation}, we introduce the smoothing weights and establish the estimates for sums over zeros needed in the proof of Theorem~\ref{thm:main}, which we give in Section~\ref{ssec:proof_main}. We can then use the theorem to bound the number of primes in short intervals as follows. 

\begin{corollary}\label{cor:pi}
Under the hypotheses of Theorem~\ref{thm:main}, write
$\Delta\pi=\pi(x+h,q,a)-\pi(x,q,a)$ and
\begin{equation}\label{eqn:Rpi_def}
    R_q(x,h)=\sqrt{x}\log(xq^2)\mathcal E_q(x,h)
             +0.52\log(xq^2)+0.0451\sqrt{x}\log x.
\end{equation}
Then we have
\begin{equation}\label{eqn:pi_two_sided}
    \frac{h/\varphi(q)-R_q(x,h)}{\log(x+h)}
    \leq\Delta\pi\leq
    \frac{h/\varphi(q)+R_q(x,h)}{\log x}.
\end{equation}
In particular,
\begin{equation}\label{eqn:pi_error}
    \left|\Delta\pi-\frac{h}{\varphi(q)\log x}\right|
    \leq\frac{R_q(x,h)}{\log x}
      +\frac{h\log(1+h/x)}{\varphi(q)\log x\log(x+h)}.
\end{equation}
\end{corollary}

Legendre's conjecture is the statement that there is a prime between any two consecutive squares. This remains out of reach, even on the condition of RH. However, it can be shown that RH implies the existence of a prime between any two consecutive cubes.  Indeed, this follows directly from Theorem 10 of Schoenfeld \cite{Schoenfeld}. Recent related works can be found in \cite{CullyHugill2023, CullyHugillJohnston2023, CullyHugillJohnston2025, CullyHugillLee2022, CullyHugillLee2024, Dudek2016, Ingham1937}. Our next two results show that GRH allows us to establish results for primes in arithmetic progressions between cubes.

\begin{corollary}\label{cor:cubes}
Assume the GRH for Dirichlet $L$-functions. Suppose $q\geq3$ and $(a,q)=1$, and put
\begin{equation}\label{eqn:cube_threshold}
    m_0(q)=\left\lceil 7\varphi(q)^2
       \bigl(\log(7\varphi(q))\bigr)^4\right\rceil.
\end{equation}
For every integer $n\geq m_0(q)$, there is a prime $p\equiv a\pmod q$ satisfying
\begin{equation*}
    n^3 < p < (n+1)^3.
\end{equation*}
\end{corollary}

For each fixed modulus $q$, Corollary~\ref{cor:cubes} leaves only finitely many intervals to check. For small $q$, this check is quite modest. In Corollary~\ref{cor:cubes_small} below, we carry it out for $\varphi(q)\leq5$ and determine the least $N(q)$ for which the conclusion holds for all $n\geq N(q)$ in every reduced residue class modulo $q$.

\begin{corollary}\label{cor:cubes_small}
Assume the GRH for Dirichlet $L$-functions. Let $q\geq3$ satisfy $\varphi(q)\leq5$, and suppose $(a,q)=1$. Put
\begin{equation*}
    N(q) =
    \begin{cases}
        1 &\text{if $q\in\{3,4,6\}$,}\\
        2 &\text{if $q\in\{5,8,10,12\}$.}
    \end{cases}
\end{equation*}
For every integer $n\geq N(q)$, there is a prime $p\equiv a\pmod q$ with $$n^3<p<(n+1)^3.$$
\end{corollary}

\begin{proof}
Since $\varphi(q)$ is even for $q\geq3$, only the values $2$ and $4$ occur here. The corresponding moduli are $3,4,6$ and $5,8,10,12$, respectively. By \eqref{eqn:cube_threshold}, the cutoffs are $m_0(q)=1\,359$ and $m_0(q)=13\,809$, respectively. Corollary~\ref{cor:cubes} establishes the result for every $n\geq m_0(q)$.

Next, for each integer $n$ with $N(q)\leq n<m_0(q)$, we scan the integers strictly between $n^3$ and $(n+1)^3$ until a prime has been found in every reduced class modulo $q$. 

Finally, $(0,1)$ contains no prime, and none of the primes $2,3,5,7$ in $(1,8)$ is congruent to $1$ modulo any $q\in\{5,8,10,12\}$. Hence, $N(q)$ is sharp as a bound uniform over the reduced classes modulo $q$.
\end{proof}

\section{Notation and preparatory bounds}\label{sec:notation}

Throughout, $\chi$ denotes a character modulo $q$ and $\chi^*$ denotes the primitive character that induces it. If $(a,q) = 1$, then
\begin{align*}
    \psi(x,q,a)
    &= \frac{1}{\varphi(q)} \sum_{\chi} \overline{\chi}(a) \psi(x,\chi),
    \quad\text{where}\quad
    \psi(x,\chi) = \sum_{n\leq x} \Lambda(n)\chi(n).
\end{align*}
Further, let
\begin{equation*}
    \psi_1(x,q,a)
    = \sum_{\substack{n\leq x\\n\equiv a\imod{q}}} \Lambda(n) (x-n)
    = \int_0^x \psi(t,q,a)\,dt
\end{equation*}
and use character orthogonality to obtain
\begin{equation*}
    \psi_1(x,q,a)
    = \frac{1}{\varphi(q)} \sum_{\chi} \overline{\chi}(a) \psi_1(x,\chi),
    \quad\text{where}\quad
    \psi_1(x,\chi) = \int_0^x \psi(t,\chi)\,dt.
\end{equation*}
For $0<\tau\leq h/2$ with $\tau<x$, define the endpoints
\begin{align*}
    A_+ &= x-\tau,\\
    A_- &= x,\\
    B_+ &= x+h,\\
    B_- &= x+h-\tau.
\end{align*}
The upper and lower trapezoidal weights are
\begin{equation*}
    w_\pm(n)=
    \begin{cases}
        (n-A_\pm)/\tau,
            & A_\pm\leq n<A_\pm+\tau,\\
        1,  & A_\pm+\tau\leq n\leq B_\pm,\\
        (B_\pm+\tau-n)/\tau,
            & B_\pm<n\leq B_\pm+\tau,\\
        0,  & \text{otherwise.}
    \end{cases}
\end{equation*}
Write $[a]_q=\{n:n\equiv a\pmod q\}$, $W_\pm=\sum_{n\in[a]_q}\Lambda(n)w_\pm(n)$, and introduce the averaging operator
\begin{equation}\label{eqn:averaging_operator}
    \mathcal D_\pm F
    :=\frac1\tau\left(
        \int_{B_\pm}^{B_\pm+\tau}F(t)\,dt
       -\int_{A_\pm}^{A_\pm+\tau}F(t)\,dt\right).
\end{equation}
Then
\begin{equation}\label{eqn:window}
    W_-\leq\psi(x+h,q,a)-\psi(x,q,a)\leq W_+,
\end{equation}
and orthogonality gives
\begin{equation}\label{eqn:door_upp_1-cmb}
    W_\pm=\frac1{\varphi(q)}\sum_\chi\overline\chi(a)
        \mathcal D_\pm\psi(\,\cdot\,,\chi).
\end{equation}

Write $\varrho=\beta+i\gamma$ and $\varrho_\chi=\beta_\chi+i\gamma_\chi$ for the non-trivial zeros of $\zeta(s)$ and $L(s,\chi)$, respectively. We count zeros with multiplicity and put
\begin{equation}\label{eqn:S_definition}
    S_\pm(z)=\frac{
       (B_\pm+\tau)^{z+1}-B_\pm^{z+1}
       -(A_\pm+\tau)^{z+1}+A_\pm^{z+1}}
       {z(z+1)}.
\end{equation}
For brevity, we write
\begin{equation}\label{eqn:Z_definition}
    Z_\pm=\frac1\tau\sum_{\varrho}S_\pm(\varrho)
        +\frac1\tau\sum_{\chi\ne\chi_0}\overline\chi(a)
           \sum_{\varrho_{\chi^*}}S_\pm(\varrho_{\chi^*}).
\end{equation}
A central ingredient in this paper is
\begin{equation}\label{eqn:explicit_formulae}
    W_\pm = \frac{h\pm\tau-Z_\pm}{\varphi(q)} + R_{\pm},
\end{equation}
where $R_{\pm}$ is bounded in Proposition~\ref{prop:door_both_3}.
The remainder of this section gives the zero-sum bounds that we use to estimate $Z_\pm$.

\subsection{Sums over the zeros of the Riemann zeta-function}\label{ssec:sum_Riemann_zeta}

We first collect the zero-counting and tail bounds for $\zeta(s)$.

\begin{lemma}\label{lem:results_collected}
Let $N(T)$ count the non-trivial zeros $\varrho=\beta+i\gamma$ of
$\zeta(s)$ with $0<\gamma\leq T$, with multiplicity, and put
\begin{equation*}
    Q(T)=N(T)-\frac{T}{2\pi}\logb{\frac{T}{2\pi e}}-\frac78.
\end{equation*}
If $T\geq2\pi$, then
\begin{equation}\label{eqn:NT_est}
    |Q(T)|\leq\min\left\{0.28\log T,\,
        0.1038\log T+0.2573\log\log T+9.3675+\frac78\right\}=:R(T).
\end{equation}
A straightforward consequence of \eqref{eqn:NT_est} is that
\begin{equation}\label{eqn:use_me_instead}
    N(T) \leq \frac{T\log{T}}{2\pi}.
\end{equation}
Finally, we have
\begin{equation}\label{eqn:Skewes}
    \sum_{|\gamma| \geq T} \frac{1}{\gamma^2} \leq \frac{\log{T}}{\pi T}
    \quad\text{for all}\quad T\geq 2\pi.
\end{equation}
\end{lemma}

\begin{proof}
The bound \eqref{eqn:NT_est} follows by combining bounds from Brent--Platt--Trudgian~\cite[Cor.~1]{BPT_mean_square} and Hasanalizade--Shen--Wong~\cite[Cor.~1.2]{HasanalizadeShenWong}.
Finally, Skewes proved \eqref{eqn:Skewes} for $T\geq\gamma_1$ in~\cite[Lem.~1(ii)]{Skewes}, where $\gamma_1$ is the first positive zero ordinate. At a zero ordinate $T>\gamma_1$, the inclusive bound follows by taking the cutoff to $T$ from below. The same bound holds for $2\pi\leq T\leq\gamma_1$, since~\cite[Lem.~1(iii)]{Skewes} gives $\sum_{\gamma>0}\gamma^{-2}<0.0233$, and $\log T/(\pi T)\geq\log\gamma_1/(\pi\gamma_1)>0.0466$ in this range.
\end{proof}

We also require the following result from Brent, Platt, and Trudgian (see~\cite{BrentAccurate}), which refines a well-known result from Lehman~\cite[Lem.~1]{Lehman}.

\begin{lemma}[Brent, Platt, Trudgian]\label{lem:BPT}
Let $A_0=2.067$, $A_1=0.059$, and $A_2=1/150$. Suppose
$2\pi \leq T_0\leq U < V$ and
$\phi:[T_0,\infty)\to[0,\infty)$ is twice continuously
differentiable, with $\phi'(t)\leq0$ and $\phi''(t)\geq0$.
Then~\cite[Lem.~3]{BrentAccurate} gives
\begin{equation*}
    \sum_{U\leq\gamma\leq V}'\phi(\gamma)
       =\frac1{2\pi}\int_U^V\phi(t)\log\frac{t}{2\pi}\,dt
         +\phi(V)Q^*(V)-\phi(U)Q^*(U)+\mathcal E(U,V),
\end{equation*}
where
\begin{equation*}
    |\mathcal E(U,V)|\leq
      2(A_0+A_1\log U)|\phi'(U)|
      +(A_1+A_2)\frac{\phi(U)}{U}.
\end{equation*}
The prime indicates half weight for a zero at either endpoint. Accordingly, $Q^*(T)$ is the average of the left- and right-hand limits of $Q$ at $T$. Since $R$ is continuous, \eqref{eqn:NT_est} also gives $|Q^*(T)|\leq R(T)$.
\end{lemma}

In the two zero-sum estimates below, it is convenient to write
\begin{equation}\label{eqn:UV_def}
    U=\left(1+\frac{h+\tau}{x}\right)^{1/2},\qquad
    V=\left(1-\frac{\tau}{x}\right)^{-1/2}.
\end{equation}
Using the ingredients above, we can prove the following result.

\begin{proposition}\label{prop:sum_over_zeros_RZF}
Suppose that $\kappa_1, \kappa_2 \geq 1$ are real parameters such that $\kappa_1 \leq 2 \kappa_2$. If the RH is true, $\kappa_1\sqrt{x} \leq h < (\kappa_1 / 2\pi) x$, $\kappa_2\sqrt{x} \leq \tau \leq h/2$, $\tau<x$, and $x\geq e^{10}$, then
\begin{equation*}
    \left|\sum_\varrho\frac{S_\pm(\varrho)}\tau\right|
    \leq\left(\Omega_1(x)\log\frac h\tau+\Omega_2(x)\right)
       \sqrt{x}\log x.
\end{equation*}
where
\begin{align*}
    \Omega_1(x) &= \frac{U}{\pi},\\
    \Omega_2(x) &= \frac{\kappa_1V}{2\pi}\left(1+\frac\tau h\right)
        +\frac{2U^3}{\kappa_2\pi}
        +\frac U\pi\log\frac{\kappa_2}{\kappa_1}
        +\frac{2U}{\log x}E\left(\frac{\kappa_1x}{h},\frac{\kappa_2x}{\tau}\right),
\end{align*}
and
\begin{equation*}
    E(T_1,T_2) = 2\left(\frac{R(T_2)}{T_2} + \frac{R(T_1)}{T_1} + \frac{A_1 + A_2 + 2 (A_0+A_1\log{T_1})}{T_1^2} \right).
\end{equation*}
\end{proposition}

\begin{proof}
Put $T_1=\kappa_1x/h$ and $T_2=\kappa_2x/\tau$, and split
\begin{equation*}
    \sum_\varrho\frac{S_\pm(\varrho)}\tau
       =\Sigma_1+\Sigma_2+\Sigma_3,
\end{equation*}
where
\begin{align*}
    \Sigma_1 = \sum_{|\gamma|\leq T_1}
                  \frac{S_\pm(\varrho)}\tau,\qquad
    \Sigma_2 = \sum_{T_1<|\gamma|\leq T_2}
                  \frac{S_\pm(\varrho)}\tau,\qquad
    \Sigma_3 &= \sum_{|\gamma|>T_2}
                  \frac{S_\pm(\varrho)}\tau.
\end{align*}
We have $T_1>2\pi$ and $T_2\geq T_1$.
For $X\geq Y>\tau$ and $z\notin\{0,-1\}$, we use the identities
\begin{align}
    \frac{(X+\tau)^{z+1}-X^{z+1}-Y^{z+1}+(Y-\tau)^{z+1}}{\tau z(z+1)}
    &=\frac1{\tau z}\left(\int_X^{X+\tau}t^z\,dt-\int_{Y-\tau}^Y t^z\,dt\right) \label{eqn:one_integral} \\
    &= \frac1\tau\int_X^{X+\tau}\int_{t-X+Y-\tau}^t u^{z-1}\,du\,dt. \label{eqn:two_integral}
\end{align}

First, the RH, \eqref{eqn:two_integral} with
$(X,Y)\in\{(x+h,x),(x+h-\tau,x+\tau)\}$,
$h\geq\kappa_1\sqrt{x}$, and Lemma
\ref{lem:results_collected} imply
\begin{equation*}
\begin{aligned}
    |\Sigma_1|
       \leq \frac1\tau\sum_{|\gamma|\leq T_1}
          \int_{x+h}^{x+h+\tau}
          \int_{t-h-\tau}^t u^{-1/2}\,du\,dt
       &\leq\frac{h+\tau}{\sqrt{x-\tau}}\sum_{|\gamma|\leq T_1}1
       =\frac{h+\tau}{\sqrt{x-\tau}}\,2N(T_1)\\
       &\leq\frac{h+\tau}{\sqrt{x-\tau}}
           \frac{T_1\log T_1}{\pi}\\
       &\leq\frac{\kappa_1\sqrt{x}\log x}{2\pi}
           \left(1+\frac\tau h\right)V.
\end{aligned}
\end{equation*}
Next, if $T_1=T_2$, the sum $\Sigma_2$ is empty. For $T_1<T_2$, apply Lemma~\ref{lem:BPT} with $\phi(t)=t^{-1}$ to the zeros with $\gamma>0$, initially taking the cutoffs away from zero ordinates. For this choice of $\phi$, the terms $\phi(T_2)Q(T_2)$, $\phi(T_1)Q(T_1)$, and $\mathcal E(T_1,T_2)$ have total absolute value at most $E(T_1,T_2)/2$. The zeros with $\gamma<0$ contribute the same amount by symmetry, so, since $T_1T_2\leq x$, we obtain
\begin{equation}\label{eqn:BPT_applied}
\begin{aligned}
    \sum_{T_1<|\gamma|\leq T_2}\frac1{|\gamma|}
      &\leq\frac1{2\pi}\left[
            \log^2\frac{T_2}{2\pi}-\log^2\frac{T_1}{2\pi}
          \right]+E(T_1,T_2)\\
      &=\frac1{2\pi}\log\frac{T_1T_2}{4\pi^2}
                   \log\frac{T_2}{T_1}+E(T_1,T_2)\\
      &\leq\frac{\log x}{2\pi}\log\frac{T_2}{T_1}
                   +E(T_1,T_2).
\end{aligned}
\end{equation}
If a cutoff is a zero ordinate, we first pass to the limit from above in the first bound in \eqref{eqn:BPT_applied}, which recovers the half-open sum. We then use $T_1T_2\leq x$ as before. The last bound also holds when $T_1=T_2$, since the sum is empty.
From \eqref{eqn:one_integral}, the RH, and
\eqref{eqn:BPT_applied}, we obtain
\begin{equation*}
\begin{aligned}
    |\Sigma_2|
    &\leq\frac2\tau\sum_{T_1<|\gamma|\leq T_2}
        \int_{x+h}^{x+h+\tau}\frac{t^{1/2}}{|\gamma|}\,dt\\
    &\leq2\sqrt{x}\,U\sum_{T_1<|\gamma|\leq T_2}
                  \frac1{|\gamma|}\\
    &\leq\sqrt{x}\,U\left[
        \frac{\log x}{\pi}\log\frac{T_2}{T_1}
        +2E(T_1,T_2)\right].
\end{aligned}
\end{equation*}
Finally, \eqref{eqn:Skewes} and
$\tau\geq\kappa_2\sqrt{x}$ give
\begin{equation*}
\begin{aligned}
    |\Sigma_3|
       \leq\frac{4x^{3/2}U^3}{\tau}
           \sum_{|\gamma|>T_2}\frac1{\gamma^2}
       \leq\frac{4\sqrt{x}\,U^3}{\kappa_2\pi}\log T_2
       &\leq\frac{2\sqrt{x}\log x}{\kappa_2\pi}U^3.
\end{aligned}
\end{equation*}
Adding the three bounds proves the proposition.
\end{proof}

\subsection{Sums over the zeros of \texorpdfstring{$L(s,\chi)$}{L(s,chi)}}\label{ssec:sum_Ls_chi}

We now turn to the corresponding bounds for Dirichlet $L$-functions.

\begin{lemma}\label{lem:results_collected_chi}
Suppose that $\chi$ is a primitive character modulo $d\geq3$. If $T\geq5/7$, the number $N(T,\chi)$ of non-trivial zeros $\varrho_\chi=\beta_\chi+i\gamma_\chi$ of $L(s,\chi)$ with $|\gamma_\chi|\leq T$ satisfies
\begin{equation}\label{eqn:NT_est_chi}
\left|N(T,\chi)-\frac{T}{\pi}\log\frac{dT}{2\pi e}\right|
\leq\min\{0.247\log(dT)+6.894,\,0.298\log(dT)+4.358\}.
\end{equation}
In particular, if $T\geq10.146$, then
\begin{equation}\label{eqn:use_me_instead_chi}
    N(T,\chi)\leq\frac{1.08\,T\log(dT)}\pi.
\end{equation}
\end{lemma}

\begin{proof}
The bound \eqref{eqn:NT_est_chi} is~\cite[Cor.~1.2]{BennettMartinOBryantRechnitzer}. In particular,
\begin{equation*}
    N(T,\chi)\leq\frac{T\log(dT)}\pi
      \left(1+\frac{0.247\pi}{T}
      +\frac{6.894\pi/T-\log(2\pi e)}{\log(dT)}\right).
\end{equation*}
For $T\geq10.146$, we have $6.894\pi/T<\log(2\pi e)$. Since $dT>1$, the final term in parentheses is negative. Thus
\begin{equation*}
    N(T,\chi)\leq\frac{T\log(dT)}\pi
       \left(1+\frac{0.247\pi}{T}\right)
    <\frac{1.08\,T\log(dT)}\pi,
\end{equation*}
which proves the claim.
\end{proof}

Here $N(T,\chi)$ counts both signs of $\gamma_\chi$, as well as any central zeros. Thus, there is no factor of $2$ when we use it to count zeros with $|\gamma_\chi|\leq T$. We also need a weighted version of \eqref{eqn:NT_est_chi}, which follows by partial summation.

\begin{lemma}\label{lem:general_sum_over_zeros_DLF}
Let $\chi$ be a primitive character of conductor $d\geq3$, and let
$\phi:[T_0,\infty)\to[0,\infty)$ be continuously differentiable with
$\phi'(t)\leq0$, where $T_0\geq 5/7$. If $T_0\leq U<V$, then
\begin{equation}
    \sum_{U<|\gamma_\chi|\leq V}\phi(|\gamma_\chi|)
    =\frac{\log d}{\pi}\int_U^V\phi(t)\,dt
     +\frac1\pi\int_U^V\phi(t)\logb{\frac{t}{2\pi}}\,dt
     +E_\chi(U,V),
\end{equation}
where
\begin{equation}
    |E_\chi(U,V)|\leq
       2\phi(U)\bigl(0.247\log(dU)+6.894\bigr)
       +0.247\int_U^V\frac{\phi(t)}{t}\,dt.
\end{equation}
\end{lemma}
\begin{proof}
Write $Q_\chi(t)=N(t,\chi)-(t/\pi)\log(dt/(2\pi e))$ and
$R_\chi(t)=0.247\log(dt)+6.894$. Partial summation gives
\begin{equation*}
    E_\chi(U,V)=\phi(V)Q_\chi(V)-\phi(U)Q_\chi(U)
        -\int_U^V\phi'(t)Q_\chi(t)\,dt.
\end{equation*}
By \eqref{eqn:NT_est_chi}, its absolute value is at most
\begin{align*}
    \phi(V)R_\chi(V)+\phi(U)R_\chi(U)-\int_U^V\phi'(t)R_\chi(t)\,dt
     &=2\phi(U)R_\chi(U)+\int_U^V\phi(t)R_\chi'(t)\,dt.
\end{align*}
Since $R_\chi'(t)=0.247/t$, this gives the stated bound.
\end{proof}
Proceeding similarly to the proof of Proposition~\ref{prop:sum_over_zeros_RZF}, we prove the following result.

\begin{proposition}\label{prop:sum_over_zeros_LSchi}
Suppose that $\kappa_3, \kappa_4 \geq 1$ are real parameters such that $\kappa_3 \leq 2\kappa_4$. If $\chi$ is a non-principal character modulo $q\geq 2$, the GRH is true, $\kappa_3\sqrt{x} \leq h \leq x^{3/4}$, $\kappa_4\sqrt{x} \leq \tau \leq h/2$, and $x\geq 10\,596.915$, then
\begin{equation*}
    \left|\sum_{\varrho_{\chi^*}}\frac{S_\pm(\varrho_{\chi^*})}{\tau}\right|
    \leq\left(\Omega_3(x)\log\frac h\tau+\Omega_4(x)\right)\sqrt{x}\log(q\sqrt{x}),
\end{equation*}
where
\begin{align*}
    \Omega_3(x) &= \frac{2U}{\pi},\\
    \Omega_4(x)
       &=\frac{1.08\kappa_3}{\pi}
            \left(1+\frac\tau h\right)V\\
       &\quad+U\left[
          \frac2\pi\log\frac{\kappa_4}{\kappa_3}
          +\frac{4h}{\kappa_3x}
             \left(0.247+\frac{7.0175}{\log(q\sqrt{x})}\right)
          \right]\\
       &\quad+\frac{4U^3}{\kappa_4}\left[
          \frac1\pi+\frac{2\tau}{\kappa_4x}
             \left(0.247+\frac{6.956}{\log(q\sqrt{x})}\right)
          \right].
\end{align*}
\end{proposition}

\begin{proof}
Put $T_3=\kappa_3x/h$, $T_4=\kappa_4x/\tau$, and
$\ell=\log(q\sqrt{x})$. We write
\begin{equation*}
    \sum_{\varrho_{\chi^*}}\frac{S_\pm(\varrho_{\chi^*})}{\tau}
    =\Sigma_4+\Sigma_5+\Sigma_6,
\end{equation*}
where
\begin{align*}
    \Sigma_4 = \sum_{|\gamma_{\chi^*}|\leq T_3}
                   \frac{S_\pm(\varrho_{\chi^*})}{\tau},\qquad
    \Sigma_5 = \sum_{T_3<|\gamma_{\chi^*}|\leq T_4}
                   \frac{S_\pm(\varrho_{\chi^*})}{\tau},\qquad
    \Sigma_6 &= \sum_{|\gamma_{\chi^*}|>T_4}
                   \frac{S_\pm(\varrho_{\chi^*})}{\tau}.
\end{align*}
Since $x\geq10\,596.915>10.146^4$, we have
$T_3\geq x^{1/4}\geq10.146$. Also
$\kappa_3\leq2\kappa_4$ implies $T_3\leq T_4$.

First, write $d$ for the conductor of $\chi^*$, so $3\leq d\leq q$. In the applications of Lemma~\ref{lem:general_sum_over_zeros_DLF} below, replacing $d$ by $q$ on the right-hand side only enlarges the resulting bounds.
The GRH, \eqref{eqn:two_integral},
$h\geq\kappa_3\sqrt{x}$, and
\eqref{eqn:use_me_instead_chi} give
\begin{equation*}
\begin{aligned}
    |\Sigma_4|
       &\leq\frac{h+\tau}{\sqrt{x-\tau}}
           \sum_{|\gamma_{\chi^*}|\leq T_3}1\\
       &\leq\frac{h+\tau}{\sqrt{x-\tau}}
           \frac{1.08\,T_3\log(dT_3)}\pi\\
       &\leq\frac{1.08\kappa_3\sqrt{x}\,\ell}{\pi}
           \left(1+\frac\tau h\right)V.
\end{aligned}
\end{equation*}

Next, if $T_3<T_4$, Lemma~\ref{lem:general_sum_over_zeros_DLF} with $\phi(t)=t^{-1}$ gives the bound below, since $\log(dT_3)\leq\ell$ and $0.247\int_{T_3}^{T_4}t^{-2}\,dt\leq0.247/T_3=(2/T_3)(0.1235)$, where $6.894+0.1235=7.0175$. That is,
\begin{equation}\label{eqn:L_applied}
\begin{aligned}
    \sum_{T_3<|\gamma_{\chi^*}|\leq T_4}\frac1{|\gamma_{\chi^*}|}
      &\leq\frac{\log q}{\pi}\log\frac{T_4}{T_3}
           +\frac1{2\pi}\left[
                \log^2\frac{T_4}{2\pi}
                -\log^2\frac{T_3}{2\pi}\right]
                +\frac{2h}{\kappa_3x}
             (0.247\ell+7.0175)\\
      &\leq\frac\ell\pi\log\frac{T_4}{T_3}
           +\frac{2h}{\kappa_3x}
             (0.247\ell+7.0175).
\end{aligned}
\end{equation}
For the second inequality, we factor the difference of squares as in \eqref{eqn:BPT_applied}. If $T_3=T_4$, the sum is empty, so \eqref{eqn:L_applied} holds in this case as well. It follows from
\eqref{eqn:one_integral} and \eqref{eqn:L_applied} that
\begin{equation*}
\begin{aligned}
    |\Sigma_5|
      &\leq\frac2\tau\sum_{T_3<|\gamma_{\chi^*}|\leq T_4}
           \int_{x+h}^{x+h+\tau}
              \frac{t^{1/2}}{|\gamma_{\chi^*}|}\,dt\\
      &\leq2\sqrt{x}\,U\sum_{T_3<|\gamma_{\chi^*}|\leq T_4}
              \frac1{|\gamma_{\chi^*}|}\\
      &\leq2\sqrt{x}\,U\left[
           \frac\ell\pi\log\frac{T_4}{T_3}
           +\frac{2h}{\kappa_3x}(0.247\ell+7.0175)\right].
\end{aligned}
\end{equation*}

For the tail, apply Lemma~\ref{lem:general_sum_over_zeros_DLF}
with $\phi(t)=t^{-2}$ and let the upper cutoff tend to infinity.
Using $\log(dT_4)\leq\ell$ and $0.247\int_{T_4}^\infty t^{-3}\,dt=(2/T_4^2)(0.06175)$, where $6.894+0.06175<6.956$, gives
\begin{equation}\label{eqn:not_Skewes}
\begin{aligned}
    \sum_{|\gamma_{\chi^*}|>T_4}\frac1{\gamma_{\chi^*}^2}
       &\leq\frac\tau{\kappa_4\pi x}
                \left(\log q+\log\frac{eT_4}{2\pi}\right)
                +\frac{2\tau^2}{\kappa_4^2x^2}
                (0.247\ell+6.956)\\
       &<\frac{\tau\ell}{\kappa_4\pi x}
           +\frac{2\tau^2}{\kappa_4^2x^2}
                 (0.247\ell+6.956).
\end{aligned}
\end{equation}
Therefore,
\begin{equation*}
\begin{aligned}
    |\Sigma_6|
       &\leq\frac{4x^{3/2}U^3}{\tau}
           \sum_{|\gamma_{\chi^*}|>T_4}\frac1{\gamma_{\chi^*}^2}\\
       &<U^3\left[\frac{4\sqrt{x}\,\ell}{\kappa_4\pi}
            +\frac{8\tau}{\kappa_4^2\sqrt{x}}
                 (0.247\ell+6.956)\right].
\end{aligned}
\end{equation*}
Adding the three bounds proves the proposition.
\end{proof}

\section{Proofs of the main results}\label{sec:main_results}

In Section~\ref{ssec:ef}, we bound the remainder in \eqref{eqn:explicit_formulae} before proving Theorem~\ref{thm:main} in Section~\ref{ssec:proof_main}. The proofs of Corollaries~\ref{cor:pi} and~\ref{cor:cubes} then follow in Sections~\ref{sec:proof_pi} and~\ref{sec:cubes}, respectively.

\subsection{Explicit formulae}\label{ssec:ef}

We treat the principal and non-principal contributions to \eqref{eqn:door_upp_1-cmb} separately before combining them. Throughout Section~\ref{ssec:ef}, we assume $\log x\geq10$, $1\leq\tau\leq h/2$, and $h\leq x^{3/4}$.

We will repeatedly use the identity
\begin{equation}\label{eqn:D_shift}
    \mathcal D_\pm F
    =\frac1\tau\int_0^\tau\bigl(F(B_\pm+s)-F(A_\pm+s)\bigr)\,ds,
\end{equation}
which follows directly from \eqref{eqn:averaging_operator}. The following lemma handles the contribution from integers that share a factor with $q$.

\begin{lemma}\label{lem:imprimitive}
Suppose that $F(t)=\sum_{n\leq t}b_n$, where $b_n=0$ if $(n,q)=1$ and $|b_n|\leq\Lambda(n)$ otherwise. Then $|\mathcal D_\pm F|\leq\log q$.
\end{lemma}

\begin{proof}
By \eqref{eqn:D_shift},
\begin{equation*}
    |\mathcal D_\pm F|
    \leq\sum_{\substack{A_\pm<n\leq B_\pm+\tau\\(n,q)>1}}\Lambda(n)
    =\sum_{p\mid q}\log p\cdot
       \#\{r\geq1:A_\pm<p^r\leq B_\pm+\tau\}.
\end{equation*}
Now $h+3\tau\leq5h/2\leq5x^{3/4}/2<x$, so
$(B_\pm+\tau)/A_\pm\leq(x+h+\tau)/(x-\tau)<2\leq p$. Hence each
interval $(A_\pm,B_\pm+\tau]$ contains at most one power of each prime
$p\mid q$, and the right-hand side is at most
$\sum_{p\mid q}\log p\leq\log q$.
\end{proof}

\subsubsection{The principal character}\label{ssec:principal_character}

If $\chi=\chi_0$, then $\overline\chi(a)=1$. Let $\psi(t)$ denote
the classical Chebyshev function. The difference
\begin{equation*}
    \psi(t)-\psi(t,\chi_0)
      =\sum_{\substack{p^r\leq t\\p\mid q}}\log p
\end{equation*}
is supported on powers of primes dividing $q$, so Lemma
\ref{lem:imprimitive} gives
\begin{equation}\label{eqn:principal_difference}
    \left|\mathcal D_\pm\psi(\,\cdot\,,\chi_0)
          -\mathcal D_\pm\psi\right|
       \leq \log q.
\end{equation}
For $x\geq2$, the explicit formula
\begin{equation}\label{eqn:explicit_fmla_psi1}
    \psi_1(x)=\int_0^x\psi(t)\,dt
       =\frac{x^2}{2}
        -\sum_\varrho\frac{x^{\varrho+1}}{\varrho(\varrho+1)}
        -x\log(2\pi)+\epsilon(x),
\end{equation}
holds with $1.545\leq\epsilon(x)\leq2.069$. Indeed,
\cite[Lem.~3]{CullyHugillDudek} gives the formula away from the integers,
and it extends to integer arguments by continuity of $\psi_1$ and local
uniform convergence of the zero sum. To compute $\mathcal D_\pm\psi$, we difference $\psi_1$ at the four endpoints in \eqref{eqn:averaging_operator} and divide by $\tau$. The quadratic term contributes $B_\pm-A_\pm=h\pm\tau$, the linear term cancels, and the zero sum contributes $-\tau^{-1}\sum_\varrho S_\pm(\varrho)$. There are two values of $\epsilon$ with each sign before division by $\tau$.
Their signed sum has absolute value at most $2(2.069-1.545)=1.048$.
Consequently, \eqref{eqn:principal_difference} and
\eqref{eqn:explicit_fmla_psi1} give
\begin{equation}\label{eqn:principal_formula_bound}
    \left|\mathcal D_\pm\psi(\,\cdot\,,\chi_0)
           -(h\pm\tau)+\frac1\tau\sum_\varrho S_\pm(\varrho)
    \right|
    \leq \frac{1.048}{\tau}+\log q.
\end{equation}

\subsubsection{Non-principal characters}\label{ssec:non_principal_characters}

For $x\geq2$ and a primitive non-principal character $\chi$, the explicit formula~\cite[Lem.~2.1]{DudekGrenieMolteni} gives
\begin{equation}\label{eqn:explicit_formula}
    \psi_1(x,\chi)
    = - \sum_{\varrho_{\chi}} \frac{x^{\varrho_{\chi} +1}}{\varrho_{\chi}(\varrho_{\chi}+1)}
    + \mathfrak{a}(\chi) x + \mathfrak{b}(\chi) + \mathfrak{c}(x,\chi),
\end{equation}
Here $\mathfrak a(\chi)$ and $\mathfrak b(\chi)$ are constants in $x$, and, with $a_\chi=(1-\chi(-1))/2$,
\begin{equation*}
    \mathfrak c(x,\chi)=a_\chi\log x-(1-a_\chi)x\log x
      -\sum_{m=1}^\infty\frac{x^{1-2m-a_\chi}}{(2m+a_\chi)(2m-1+a_\chi)}.
\end{equation*}

\begin{lemma}\label{lem:c_diffs}
Suppose that $\chi\neq\chi_0$. Then
\begin{equation*}
    \left|\mathcal D_\pm\psi(\,\cdot\,,\chi^*)
         +\frac1\tau\sum_{\varrho_{\chi^*}}S_\pm(\varrho_{\chi^*})\right|
    \leq\frac{h+\tau+1}{x-\tau}.
\end{equation*}
\end{lemma}

\begin{proof}
Note that $A_\pm\geq x-\tau\geq2$. Since $\mathcal D_\pm F$ is $\tau^{-1}$ times a second difference of an antiderivative of $F$, \eqref{eqn:explicit_formula} shows that the zero sum contributes $-\tau^{-1}\sum_{\varrho_{\chi^*}}S_\pm(\varrho_{\chi^*})$, the affine terms cancel, and the remaining quantity is
\begin{equation*}
    \Delta_\pm=\frac1\tau\Bigl(\mathfrak c(B_\pm+\tau,\chi^*)-\mathfrak c(B_\pm,\chi^*)
        -\mathfrak c(A_\pm+\tau,\chi^*)+\mathfrak c(A_\pm,\chi^*)\Bigr).
\end{equation*}
Write $a=a_{\chi^*}$ and
$s(X)=\sum_{m\geq1}X^{1-2m-a}/((2m+a)(2m-1+a))$, which is positive
and decreasing for $X\geq2$. If $a=0$, then the derivative of
$X\log X$ is $\log X+1$, so the contribution of $-X\log X$ to
$\Delta_\pm$ is
\begin{equation*}
    -\frac1\tau\int_0^\tau\log\frac{B_\pm+s}{A_\pm+s}\,ds
    \in\left[-\log\frac{B_\pm}{A_\pm},\,0\right],
\end{equation*}
and $\log(B_\pm/A_\pm)\leq(B_\pm-A_\pm)/A_\pm\leq(h+\tau)/(x-\tau)$.
If $a=1$, then the contribution of $\log X$ to $\Delta_\pm$ is
\begin{equation*}
    \frac1\tau\left(\log\left(1+\frac{\tau}{B_\pm}\right)
        -\log\left(1+\frac{\tau}{A_\pm}\right)\right)
    \in\left[-\frac1{A_\pm},\,0\right].
\end{equation*}
In either case, this contribution has absolute value at most
$(h+\tau)/(x-\tau)$. Next, $s(B_\pm)-s(B_\pm+\tau)$ and
$s(A_\pm)-s(A_\pm+\tau)$ both lie in $[0,s(A_\pm)]$, since $s$ is
positive and decreasing and $A_\pm\leq B_\pm$. Hence the series contributes
at most $s(A_\pm)/\tau$ to $|\Delta_\pm|$. Comparing term by term with
the case $a=0$,
\begin{equation*}
    s(A_\pm)\leq\frac12\sum_{m=1}^\infty A_\pm^{1-2m}
       =\frac{A_\pm}{2(A_\pm^2-1)}\leq\frac1{A_\pm}\leq\frac1{x-\tau}.
\end{equation*}
Since $\tau\geq1$, the result follows.
\end{proof}

If $\chi\neq\chi_0$ is not primitive, then $\chi(n)=\chi^*(n)$ whenever $(n,q)=1$, while $\chi(n)=0$ otherwise. Thus $F(t)=\psi(t,\chi)-\psi(t,\chi^*)$ satisfies the hypothesis of Lemma~\ref{lem:imprimitive}, and
\begin{equation*}
    \bigl|\mathcal D_\pm\psi(\,\cdot\,,\chi)
       -\mathcal D_\pm\psi(\,\cdot\,,\chi^*)\bigr|
    \leq\log q.
\end{equation*}
This bound holds trivially if $\chi$ is primitive. Combining it with Lemma~\ref{lem:c_diffs}, we conclude that for every $\chi\neq\chi_0$,
\begin{equation}\label{eqn:use_me_plus}
    \left|\mathcal D_\pm\psi(\,\cdot\,,\chi)
         +\frac1\tau\sum_{\varrho_{\chi^*}}S_\pm(\varrho_{\chi^*})\right|
    \leq\log q+\frac{h+\tau+1}{x-\tau}.
\end{equation}

\subsubsection{Combination}\label{ssec:explicit_formulae}

We now combine these bounds to obtain an explicit version of
\eqref{eqn:explicit_formulae}.

\begin{proposition}\label{prop:door_both_3}
Assume $\log x\geq10$, $\sqrt{x}\leq\tau\leq h/2$, and $h\leq x^{3/4}$. Then
\begin{equation}\label{eqn:door_both_3}
    \left|W_\pm-\frac{h\pm\tau-Z_\pm}{\varphi(q)}\right| \leq\log q+1.66x^{-1/4}.
\end{equation}
\end{proposition}

\begin{proof}
By \eqref{eqn:door_upp_1-cmb} and \eqref{eqn:Z_definition},
\begin{equation*}
\begin{aligned}
    W_\pm-\frac{h\pm\tau-Z_\pm}{\varphi(q)}
    ={}&\frac1{\varphi(q)}\left(\mathcal D_\pm\psi(\,\cdot\,,\chi_0)
         -(h\pm\tau)+\frac1\tau\sum_\varrho S_\pm(\varrho)\right)\\
    &+\frac1{\varphi(q)}\sum_{\chi\neq\chi_0}\overline\chi(a)
       \left(\mathcal D_\pm\psi(\,\cdot\,,\chi)
         +\frac1\tau\sum_{\varrho_{\chi^*}}S_\pm(\varrho_{\chi^*})\right).
\end{aligned}
\end{equation*}
There are $\varphi(q)-1$ non-principal characters, so \eqref{eqn:principal_formula_bound} and \eqref{eqn:use_me_plus} give
\begin{equation}\label{eqn:door_upp_3}
    \left|W_\pm-\frac{h\pm\tau-Z_\pm}{\varphi(q)}\right|
    \leq\log q+\frac{1.048}{\tau\varphi(q)}
       +\left(1-\frac1{\varphi(q)}\right)\frac{h+\tau+1}{x-\tau}.
\end{equation}
The assumptions imply $\tau\geq\sqrt{x}$ and $h+\tau\leq3x^{3/4}/2$, while $\tau\leq x^{3/4}/2$. Thus, bounding the two remaining $\varphi(q)$-dependent factors by $1$, we see that the right-hand side of \eqref{eqn:door_upp_3} is at most
\begin{equation*}
    \log q+x^{-1/4}\left[\frac{1.048}{x^{1/4}}
      +\frac{3/2+x^{-3/4}}{1-x^{-1/4}/2}\right].
\end{equation*}
The term in square brackets decreases for $x\geq e^{10}$, and is less than $1.66$ at $x=e^{10}$. This proves \eqref{eqn:door_both_3}.
\end{proof}

\subsection{Proof of Theorem~\ref{thm:main}}\label{ssec:proof_main}

To begin, we prove the following result.

\begin{proposition}\label{prop:door_both_4}
Assume the GRH. Suppose that $q\geq3$, $x\geq e^{10}$,
\begin{equation*}
    \frac{2\varphi(q)\sqrt{x}\log x}{\pi}
        \leq h\leq x^{3/4}.
\end{equation*}
Also let
\begin{align*}
    u = \frac{\varphi(q)\log x}{\pi\sqrt{x}},\qquad
    v = x^{-1/4},\qquad
    \ell_q &=\log(q\sqrt{x}),
\end{align*}
and
\begin{equation}\label{eqn:Eq_def}
\begin{aligned}
    E_q(x)={}&\frac{3v}{4\pi}
        \log\frac{\pi}{\varphi(q)v\log x}
      +\frac3{2\pi}\left[(1-u)^{-1/2}-1\right]\\
    &+\frac{1+\log(1.08)}{\pi}
         \left[\left(1+\frac{3v}{2}\right)^{3/2}-1\right]\\
    &+1.08v\left(1+\frac{3v}{2}\right)^{1/2}
         \left(0.247+\frac{7.0175}{\ell_q}\right)\\
    &+u\left(1+\frac{3v}{2}\right)^{3/2}
         \left(0.247+\frac{6.956}{\ell_q}\right).
\end{aligned}
\end{equation}
We have
\begin{equation*}
\begin{aligned}
    \frac{|W_\pm-h/\varphi(q)|}{\sqrt{x}\log(xq^2)}
    <\frac1\pi\log\frac{\pi h}{\varphi(q)\sqrt{x}\log x}
      &+\frac{3.5+\log(1.08)}{\pi}\\
    &\qquad+E_q(x)+\frac{0.52}{\sqrt{x}}.
\end{aligned}
\end{equation*}
\end{proposition}

\begin{proof}
Take
\begin{align*}
    \kappa_1=\kappa_2=\kappa_4=2,\qquad
    \kappa_3=\frac2{1.08},\qquad
    \kappa_5&=\frac{\varphi(q)\log x}{\pi},
\end{align*}
and put $\tau=\kappa_5\sqrt{x}$. Since $q\geq3$ and $\log x\geq10$,
we have $\kappa_5\geq2$. The lower bound on $h$ gives $2\tau\leq h$,
and the upper bound gives $h\leq x^{3/4}<x/\pi$ for $x\geq e^{10}$.
In particular, $\tau<x$, so both zero-sum estimates apply, and $\sqrt{x}\leq\tau\leq h/2$, so Proposition~\ref{prop:door_both_3} applies.
For brevity, we write
\begin{equation*}
    M_\pm=\frac{|W_\pm-h/\varphi(q)|}
                  {\sqrt{x}\log(xq^2)},\qquad
    L_h=\log\frac{h}{\kappa_5\sqrt{x}}.
\end{equation*}
Propositions~\ref{prop:sum_over_zeros_RZF},
\ref{prop:sum_over_zeros_LSchi}, and~\ref{prop:door_both_3}
give, under their common hypotheses,
\begin{equation*}
\begin{aligned}
    M_\pm \leq{}&\frac{L_h}{\pi}
       +\frac{\log x}{\varphi(q)\log(xq^2)}
         \left[\left(\Omega_1(x)-\frac1\pi\right)L_h
              +\Omega_2(x)+\frac{\kappa_5}{\log x}\right]\\
       &+\frac{\varphi(q)-1}{2\varphi(q)}
         \left[\left(\Omega_3(x)-\frac2\pi\right)L_h
                   +\Omega_4(x)\right]
       +\frac{\log q+1.66x^{-1/4}}{\sqrt{x}\log(xq^2)}.
\end{aligned}
\end{equation*}
We have used
$2\log(q\sqrt{x})=\log(xq^2)$ and the fact that there
are $\varphi(q)-1$ non-principal characters. Since $\log q/\log(xq^2)\leq1/2$ and $1.66x^{-1/4}/\log(xq^2)\leq1.66e^{-5/2}/10<0.02$, the last term is less than $0.52/\sqrt{x}$. Since
$\tau\leq h/2$ and $(1+t)^{1/2}\leq1+t/2$ for $t\geq0$,
\begin{equation*}
\begin{aligned}
    M_\pm \leq{}&\frac{L_h}{\pi}
       +\frac1{\varphi(q)(1+2\log q/\log x)}
         \left[\frac{3hL_h}{4\pi x}
                   +\Omega_2(x)+\frac{\kappa_5}{\log x}\right]\\
       &+\left(1-\frac1{\varphi(q)}\right)
         \left[\frac{3hL_h}{4\pi x}
                   +\frac{\Omega_4(x)}2\right]
       +\frac{0.52}{\sqrt{x}}.
\end{aligned}
\end{equation*}
For these choices, $\Omega_2(x)$ is non-negative, since
$\kappa_1=\kappa_2$. Using $(1+2\log q/\log x)^{-1}\leq1$ and collecting terms,
we obtain
\begin{equation}\label{eqn:door_both_4}
\begin{aligned}
    M_\pm \leq{}&\left(1+\frac{3h}{4x}\right)\frac{L_h}{\pi}
       +\frac{\Omega_4(x)}2
       +\frac1{\varphi(q)}\left[
           \Omega_2(x)-\frac{\Omega_4(x)}2
           +\frac{\kappa_5}{\log x}\right]
       +\frac{0.52}{\sqrt{x}}.
\end{aligned}
\end{equation}
Since $h/x\leq v$ and $0\leq L_h\leq\log(\pi/(\varphi(q)v\log x))$,
we have
\begin{equation*}
\begin{aligned}
    \frac{3hL_h}{4\pi x}+\frac{\Omega_4(x)}2
    &\leq\frac{3v}{4\pi}\log\frac{\pi}{\varphi(q)v\log x}
        +\frac1\pi
        \left(1+\frac{\varphi(q)\sqrt{x}\log x}{\pi h}\right)
        (1-u)^{-1/2}\\
    &\quad+\left(1+\frac{3h}{2x}\right)^{1/2}
       \left[\frac{\log(1.08)}{\pi}
        +\frac{1.08h}{x}\left(0.247+\frac{7.0175}{\ell_q}\right)\right]\\
    &\quad+\left(1+\frac{3h}{2x}\right)^{3/2}
       \left[\frac1\pi
          +u\left(0.247+\frac{6.956}{\ell_q}\right)\right]\\
    &\leq\frac3{2\pi}+\frac{1+\log(1.08)}{\pi}+E_q(x).
\end{aligned}
\end{equation*}
It remains to compare $\Omega_2(x)$ and $\Omega_4(x)/2$. The terms involving $V$ agree, as do the terms $U^3/\pi$. The remaining Dirichlet error terms are non-negative. Thus, with $T_1=2x/h$ and $T_2=2x/\tau$, the difference $\Omega_4(x)/2-\Omega_2(x)$ is at least
\begin{equation*}
    U\left[\frac{\log(1.08)}{\pi}
        -\frac{2E(T_1,T_2)}{\log x}\right].
\end{equation*}
The range for $h$, together with $\varphi(q)\geq2$, gives
$x^{1/4}\geq4\log x/\pi$. Since $e^{t/4}/t$ is increasing for $t>4$
and $e^{10.29/4}/10.29<4/\pi$, we have $\log x>10.29$.
Moreover, $T_1\geq2x^{1/4}>2e^{10.29/4}$ and $T_2\geq2T_1$.
Using $R(T)\leq0.28\log T$ in the definition of $E$,
monotonicity of $(\log T)/T$ and of
$(A_1+A_2+2A_0+2A_1\log T)/T^2$ on this range gives
\begin{equation*}
\begin{aligned}
    E(T_1,T_2)
    &\leq 2\bigg[
       \frac{0.28\log(2T_1)}{2T_1}
      +\frac{0.28\log T_1}{T_1}\\
    &\hspace{2.3cm}
      +\frac{A_1+A_2+2(A_0+A_1\log T_1)}{T_1^2}\bigg]
    <0.12549.
\end{aligned}
\end{equation*}
Consequently,
\begin{equation*}
    \frac{2E(T_1,T_2)}{\log x}
      <\frac{2(0.12549)}{10.29}
      <0.02440<0.02449<\frac{\log(1.08)}\pi.
\end{equation*}
The choice of $1.08$ serves two purposes. It exceeds $1+0.247\pi/10.146$ in \eqref{eqn:use_me_instead_chi}, and its logarithm divided by $\pi$ exceeds $2E(T_1,T_2)/\log x$. Substituting these bounds and $\kappa_5/(\varphi(q)\log x)=1/\pi$
into \eqref{eqn:door_both_4}
proves the proposition.
\end{proof}

We use Proposition~\ref{prop:door_both_4} to prove \eqref{eqn:SI_result_psi_explicit}, then deduce \eqref{eqn:SI_result_theta_explicit}.

\subsubsection{Proof of \eqref{eqn:SI_result_psi_explicit}}

Assume the hypotheses of Theorem~\ref{thm:main}, and retain $u,v,\ell_q$ from Proposition~\ref{prop:door_both_4}. The range for $h$ gives $u\leq v/2<1/2$. Using
\begin{equation*}
    (1-u)^{-1/2}-1\leq u(1-u)^{-1/2},\qquad
    (1+t)^{3/2}-1\leq\frac{3t}{2}(1+t)^{1/2},
\end{equation*}
with $t=3v/2$ in the second inequality, we obtain
\begin{equation}\label{eqn:AB_decomposition}
    E_q(x)\leq
       \frac{\mathfrak A_q(x)\log x}{x^{1/4}}
       +\frac{\mathfrak B_q(x)\varphi(q)\log x}{\pi\sqrt{x}},
\end{equation}
where
\begin{equation*}
\begin{aligned}
    \mathfrak A_q(x)
       &=\frac1{\log x}\bigg\{
           \frac3{4\pi}\log\frac{\pi}{\varphi(q)v\log x}\\
       &\hspace{1.75cm}
        +\left(1+\frac{3v}2\right)^{1/2}
         \left[\frac{9\log(1.08e)}{4\pi}
             +1.08\left(0.247+\frac{7.0175}{\ell_q}\right)\right]
        \bigg\},\\[3pt]
    \mathfrak B_q(x)
       &=\frac3{2\pi}(1-u)^{-1/2}
         +\left(1+\frac{3v}2\right)^{3/2}
            \left(0.247+\frac{6.956}{\ell_q}\right).
\end{aligned}
\end{equation*}
The logarithm in $\mathfrak A_q(x)$ is the sum of $(\log x)/4$ and
$\log(\pi/(\varphi(q)\log x))$. Thus
$\bigl(\mathfrak A_q(x)-3/(16\pi)\bigr)\log x$ is at most
\begin{equation*}
    \frac3{4\pi}\log\frac\pi{20}
      +\left(1+\frac{3e^{-5/2}}2\right)^{1/2} \left[\frac{9\log(1.08e)}{4\pi}
       +1.08\left(0.247+\frac{7.0175}{\log3+5}\right)\right]
      <1.98.
\end{equation*}
For the second coefficient, we use $u\leq1/2$ and the bound
\begin{equation*}
    \left(1+\frac{3e^{-5/2}}2\right)^{3/2}
      \left(0.247+\frac{6.956}{\log3+5}\right)
      <1.652.
\end{equation*}
We therefore have
\begin{equation*}
    \mathfrak A_q(x)\leq\frac3{16\pi}+\frac{1.98}{\log x},
\end{equation*}
and
\begin{equation*}
    \mathfrak B_q(x)\leq\frac3{\sqrt2\pi}+1.652.
\end{equation*}
By \eqref{eqn:AB_decomposition} and the definition of
$\mathfrak S_q(x)$, this gives
\begin{equation*}
    E_q(x)\leq\frac{\mathfrak S_q(x)\log x}{\pi x^{1/4}}.
\end{equation*}
Finally, \eqref{eqn:window} converts the weighted upper and
lower bounds from Proposition~\ref{prop:door_both_4} into
\eqref{eqn:SI_result_psi_explicit}.\qed

\subsubsection{Proof of \eqref{eqn:SI_result_theta_explicit}}
Write $y=x+h$, $D(t)=\psi(t,q,a)-\theta(t,q,a)$, and $R=\lfloor\log y/\log2\rfloor$. The increment $D(y)-D(x)$ is a sum of $\log p$ over prime powers $p^r\in(x,y]$ with $r\geq2$. For each such term, $\log p=\log(p^r)/r\leq(\log y)/r$, and $p\geq2$ forces $r\leq R$. Dropping the congruence condition and counting integers in place of primes, we obtain
\begin{align*}
    0\leq D(y)-D(x)
      \leq \log{y} \sum_{r=2}^{R} \frac{1}{r} \sum_{x^{1/r} < p \leq y^{1/r}} 1
      &\leq \log{y} \sum_{r=2}^{R} \frac{y^{1/r} - x^{1/r} + 1}{r}.
\end{align*}
By the mean value theorem, $y^{1/r}-x^{1/r}=(h/r)\xi^{1/r-1}$ for some $\xi\in(x,y)$.
Since $1/r-1<0$, this is at most $(h/r)x^{1/r-1}$.
Therefore, we further have
\begin{align*}
    0\leq D(y)-D(x)
    &\leq \log{y} \Bigg( \frac{h}{x} \sum_{r=2}^{R} \frac{x^{1/r}}{r^2}
    + \sum_{r=2}^{R} \frac{1}{r} \Bigg)
    \leq \log{y} \Bigg( \sum_{r=2}^{R} \frac{x^{1/r - 1/4}}{r^2}
    + \int_{1}^{R} \frac{dt}{t} \Bigg),
\end{align*}
where we used $h\leq x^{3/4}$ in the second inequality. The term with $r=2$ in the first sum equals $x^{1/4}/4$, and each term with $r\geq3$ is at most $x^{1/12}/r^2$. Hence, since $R\leq\log y/\log2$, we have
\begin{align*}
    0\leq D(y)-D(x)
    &\leq \log{y} \Bigg( \frac{x^{1/4}}{4} + \left(\frac{\pi^2}{6}-\frac54\right)x^{1/12}
    + \log\frac{\log y}{\log2} \Bigg).
\end{align*}
Now $h\leq x^{3/4}$ gives $\log y\leq\log x+\log(1+x^{-1/4})\leq\log x+x^{-1/4}$. Dividing by $\sqrt{x}\log x$, we obtain
\begin{equation*}
    \frac{D(y)-D(x)}{\sqrt{x}\log x}
    \leq \left(1+\frac{x^{-1/4}}{\log x}\right) \left(\frac{x^{-1/4}}{4} +\left(\frac{\pi^2}{6}-\frac54\right)x^{-5/12} +\frac{1}{\sqrt{x}}\log\frac{\log x+x^{-1/4}}{\log2}\right).
\end{equation*}
The right-hand side decreases for $x\geq e^{10}$. For the last summand, write $t=\log x$ and $g(t)=\log((t+e^{-t/4})/\log2)$. Then $g'(t)\leq1/t$ and $g(t)>2$ for $t\geq10$, so $e^{-t/2}g(t)$ decreases. Evaluating at $x=e^{10}$ gives
\begin{equation}\label{eqn:D_increment}
    0\leq D(y)-D(x)\leq 0.0451\sqrt{x}\log x.
\end{equation}
Finally, the triangle inequality gives
\begin{align*}
    \biggl|\theta(x+h,q,a)-\theta(x,q,a)-\frac{h}{\varphi(q)}\biggr|
      &\leq\biggl|\psi(x+h,q,a)-\psi(x,q,a)-\frac{h}{\varphi(q)}\biggr|
        +D(y)-D(x).
\end{align*}
Dividing by $\sqrt{x}\log(xq^2)$ and combining this bound with \eqref{eqn:SI_result_psi_explicit} and \eqref{eqn:D_increment} proves \eqref{eqn:SI_result_theta_explicit}.\qed

\subsection{Proof of Corollary~\ref{cor:pi}}\label{sec:proof_pi}

Write $\Delta\theta=\theta(x+h,q,a)-\theta(x,q,a)$ and
retain $\Delta\pi$ from the statement of the corollary.
Since every prime counted by $\Delta\pi$ satisfies
$x<p\leq x+h$, we have
\begin{equation}\label{eqn:theta_pi_sandwich}
    \log x\,\Delta\pi\leq\Delta\theta
       \leq\log(x+h)\,\Delta\pi.
\end{equation}
By \eqref{eqn:SI_result_theta_explicit} and
\eqref{eqn:Rpi_def},
\begin{equation*}
    \frac{h}{\varphi(q)}-R_q(x,h)
       \leq\Delta\theta\leq
    \frac{h}{\varphi(q)}+R_q(x,h).
\end{equation*}
Combining these inequalities gives \eqref{eqn:pi_two_sided}.
For the upper error in \eqref{eqn:pi_error}, use
\begin{equation*}
    \Delta\pi-\frac{h}{\varphi(q)\log x}
       \leq\frac{R_q(x,h)}{\log x}.
\end{equation*}
For the lower error, \eqref{eqn:pi_two_sided} gives
\begin{equation*}
\begin{aligned}
    \frac{h}{\varphi(q)\log x}-\Delta\pi
       &\leq \frac{R_q(x,h)}{\log(x+h)}
       +\frac{h}{\varphi(q)}
           \left(\frac1{\log x}-\frac1{\log(x+h)}\right)\\
       &\leq \frac{R_q(x,h)}{\log x}
       +\frac{h\log(1+h/x)}
              {\varphi(q)\log x\log(x+h)}.
\end{aligned}
\end{equation*}
This proves \eqref{eqn:pi_error}. \qed

\subsection{Proof of Corollary~\ref{cor:cubes}}\label{sec:cubes}

Write $L=\log n$, $x=n^3$, and $h=(n+1)^3-n^3$. We first show that
\begin{equation}\label{eqn:cube_key}
    L>7.2,\qquad \sqrt n>0.313\varphi(q)L^2.
\end{equation}
Let $t=\log(7\varphi(q))$ and $n_0=7\varphi(q)^2t^4$. Since $\varphi(q)\geq2$, we have $n\geq n_0\geq28(\log14)^4>e^{7.2}$. Also, $(4\log t-\log7)/t$ attains its maximum at $t=7^{1/4}e$, so
\begin{equation*}
    \frac{\log n_0}{t}
    = 2+\frac{4\log t-\log 7}{t}
    \leq 2+\frac{4}{7^{1/4}e},\qquad
    \frac{\sqrt{n_0}}{\varphi(q)(\log n_0)^2}
    \geq\frac{\sqrt7}{(2+4/(7^{1/4}e))^2}>0.313.
\end{equation*}
Since $\sqrt u/(\log u)^2$ increases for $u>e^4$, this proves \eqref{eqn:cube_key}.

In particular, $\log x=3L>21.6$ and $3n^2\leq h\leq3.01n^2\leq x^{3/4}$. The lower bound on $h$ in Theorem~\ref{thm:main} follows from $\sqrt n\geq(2/\pi)\varphi(q)L$, which is immediate from \eqref{eqn:cube_key}. The same estimate gives
\begin{equation*}
    \frac{\mathfrak S_q(x)\log x}{x^{1/4}}
    \leq \frac{9L}{16}e^{-3L/4}+1.98\pi e^{-3L/4}
    +\frac{3(3/(\sqrt2\pi)+1.652)}{0.313L}e^{-L}<0.049,
\end{equation*}
since each term decreases for $L\geq7.2$.

Write $y=\log\varphi(q)$. Since $\varphi(p^k)^2\geq p^k$ for every prime power except $2$, we have $q\leq2\varphi(q)^2$. Using this in the first factor and $h\leq3.01n^2$ in the second gives
\begin{equation*}
    \log(xq^2)\leq3L+4y+2\log2,
    \qquad \pi\mathcal E_q(x,h)\leq\frac L2-y+2.81.
\end{equation*}
Here, the constant in the second bound follows from
$$\log(3.01\pi/(3L))+\log(1.08)+3.5+0.049<2.81$$ for $L\geq7.2$.
The product of the two upper bounds decreases for $y\geq\log2$. Therefore, we may bound it by its value at $y=\log2$.

By \eqref{eqn:SI_result_theta_explicit}, the absolute value $| \theta(x+h,q,a) - \theta(x,q,a) - h/\varphi(q) |$, divided by $n^{3/2}L^2$, is at most
\begin{equation*}
    \frac1\pi\left(3+\frac{6\log2}{L}\right)
        \left(\frac12+\frac{2.81-\log2}{L}\right)
    +\frac{0.1353}{L}+\frac{2.6}{n^{3/2}L}<0.924,
\end{equation*}
where we used $\log(xq^2)\leq5L$ in the last term and evaluated the resulting bound at $L=7.2$. The main term in the same units is at least $3\sqrt n/(\varphi(q)L^2)>0.939$ by \eqref{eqn:cube_key}. So, we have 
\begin{equation*}
    \theta((n+1)^3,q,a)-\theta(n^3,q,a)
    \geq (0.939 - 0.924) n^{3/2}L^2
    > 0 .
\end{equation*}
Hence, there is a prime $p\equiv a\pmod q$ with $n^3<p\leq(n+1)^3$. Since $(n+1)^3$ is composite, the upper inequality is strict. \qed

\section*{Statement on the use of AI}
Generative AI tools assisted with proofreading and presentation, with checking algebraic and numerical estimates, and with the finite verification. The authors take responsibility for the mathematical content and conclusions.

\end{document}